\documentclass[12pt, reqno]{amsart}
\usepackage[utf8]{inputenc}
\usepackage{amsmath}
\usepackage{amsfonts}
\usepackage{amssymb}
\usepackage{amsthm}
\usepackage{booktabs,upquote}
\usepackage{bm}
\usepackage{bbm}
\usepackage{xcolor}
\usepackage{url}
\usepackage[hidelinks]{hyperref}
\usepackage{mathtools}

\usepackage{graphicx,tikz}

\numberwithin{equation}{section}

\theoremstyle{plain}
\newtheorem{theorem}{Theorem}[section]
\newtheorem{lemma}[theorem]{Lemma}

\newtheorem{proposition}[theorem]{Proposition}
\newtheorem{example}[theorem]{Example}

\newtheorem{conjecture}[theorem]{Conjecture}
\newtheorem{remark}[theorem]{Remark}

\newcommand{\Q}{\mathbb{Q}}
\newcommand{\be}{\begin{equation}}
	\newcommand{\ee}{\end{equation}}
\newcommand{\Z}{\mathbb{Z}}
\newcommand{\F}{\mathbb{F}}
\newcommand{\cC}{\mathcal{C}}
\newcommand{\cP}{\mathcal{P}}
\newcommand{\cS}{\mathcal{S}}
\newcommand{\zero}{\mathbf{0}}
\DeclareMathOperator{\wt}{wt}
\allowdisplaybreaks[1]

\title[cubic Erd\H{o}s--Selfridge curves]{Rational points on cubic Erd\H{o}s--Selfridge curves}
\author{Pranabesh Das}
\address{Xavier University of Louisiana, Department of Mathematics, New Orleans, LA 70125, USA}
\email{pranabesh.math@gmail.com}



\allowdisplaybreaks

\begin{document}
	\date{}
	
	\begin{abstract}
		For integers $k,\ell \geq 2$, the Erd\H{o}s--Selfridge curve defined as
		\begin{align*}
			\mathcal{C}_{k,\ell}\colon\quad
			y^\ell=(x+1)(x+2)\cdots(x+k).
		\end{align*}
		A rational point on $\mathcal{C}_{k,\ell}$ is called trivial if $y=0$. In this paper, we show that $\mathcal{C}_{k,3}$ has no non-trivial rational points for $2\leq k\leq 200$
		with $3\nmid k$.
		
	\end{abstract}
	
	\maketitle
	
	\section{\bf Introduction}
	
	In 1975, Erd\H{o}s and Selfridge \cite{ES1975} proved that the equation
	\begin{equation}\label{eq:general}
		x(x+1)\cdots (x+k-1)=y^\ell
	\end{equation}
	has no solution in integers $x\geq0$, $y>0$ and $k,\ell\geq2$.
	It is natural to ask for the rational solutions of \eqref{eq:general}. We call a solution \emph{trivial} if $y=0$.
	
	Sander \cite{San1999} and Lakhal and Sander \cite{LS2003} studied this question for small values of $k\leq 6$. They proposed the following conjecture.
	
	\begin{conjecture}[Sander\cite{San1999}]\label{conj1}
		Let $k,\ell\geq 2$ be integers. Then the only non-trivial
		rational solutions of
		\[
		x(x+1)\cdots (x+k-1)=y^\ell
		\]
		are given by the following.
		
		\begin{itemize}
			\item If $(k,\ell)=(2,2)$, then
			\[
			(x,y)=\left(\frac{a^2}{b^2-a^2},
			\frac{ab}{b^2-a^2}\right),
			\]
			where $a,b$ are nonzero integers with $a\ne\pm b$.
			
			\item If $(k,\ell)=(2j,2)$, where $j\geq 2$ is an even
			integer, then
			\[
			(x,y)=\left(\frac{-2j+1}{2},
			\pm\frac{1}{2^j}\prod_{i=1}^{j}(2i-1)\right).
			\]
			
			\item If $(k,\ell)=(3,3)$, then
			\[
			(x,y)=\left(-\frac{4}{3},\frac{2}{3}\right)
			\quad\text{or}\quad
			(x,y)=\left(-\frac{2}{3},-\frac{2}{3}\right).
			\]
		\end{itemize}
	\end{conjecture}
	
	Bennett, Bruin, Gy\H{o}ry and Hajdu \cite{BBGH2006} treated the case
	$2\leq k\leq11$. Gy\H{o}ry, Hajdu and Pint\'er
	\cite[Corollary~1.1]{GHP2009} proved that \eqref{eq:general} has no
	solution in positive rational numbers $x,y$ for $2\leq k\leq34$
	and $(k,\ell)\ne(2,2)$. The restriction on the signs is important.
	For instance, when $k=\ell=3$, the pairs
	\[
	(x,y)=\left(-\frac{4}{3},\frac{2}{3}\right),\quad
	\left(-\frac{2}{3},-\frac{2}{3}\right)
	\]
	are non-trivial rational solutions of \eqref{eq:general}.
	
	For arbitrary $k\geq2$, Bennett and Siksek \cite[Theorem~1]{BS2016}
	proved that if \eqref{eq:general} has a non-trivial rational solution
	with $\ell$ prime and $(k,\ell)\ne(2,2)$, then $\ell<\exp(3^k)$.
	Das and Pratt \cite{DP2026} improved this bound for sufficiently large $k$.
	In a different direction, Pratt \cite[Theorem~1.1]{Pratt2024} proved that for
	sufficiently large $k$ there are no non-trivial rational solutions
	when $\ell$ is a prime satisfying
	$5\leq\ell\leq(\log\log k)^{1/5}$ and $\ell\nmid k$.
	For $\ell=3$, Pratt \cite[Theorem~1.3]{Pratt2024} gave a lower
	bound for the denominator of a non-trivial rational solution when
	$k$ is sufficiently large and $3\nmid k$.
	
	We now fix $\ell=3$. Conjecture~\ref{conj1} implies that
	\eqref{eq:general} has no non-trivial rational solutions
	for $k\geq 2$, except for the two solutions mentioned above
	when $k=3$.
	
	For the rest of the paper, we replace $x$ by $x+1$ in
	\eqref{eq:general}. Following \cite{DLSS2023}, we write
	\[
	\Delta_0=(x+1)(x+2)\cdots(x+k)
	\quad\text{and}\quad
	\Delta_a=\frac{\Delta_0}{x+a},\qquad 1\leq a\leq k,
	\]
	where the quotient is taken in $\Q[x]$.
	
	We prove the following result for the affine curve
	\begin{equation}\label{eq:curve}
		\mathcal{C}_{k,3}\colon\quad
		y^3=\Delta_0=\prod_{j=1}^k(x+j).
	\end{equation}
	
	\begin{theorem}\label{thm:main}
		Let $2\leq k\leq 200$ and $3\nmid k$. Then
		\[
		\mathcal{C}_{k,3}(\Q)=\{(-j,0):1\leq j\leq k\}.
		\]
	\end{theorem}
	
	The condition $3\nmid k$ implies that the denominator of $x$ in lowest
	terms is a cube. Thus a point with $y\ne0$ gives a solution of
	\begin{equation}\label{eq:ap}
		N(N+D)\cdots(N+(k-1)D)=z^3,\qquad \gcd(N,D)=1,
	\end{equation}
	where $N,z\in\Z$, $z\ne0$ and $D$ is a positive cube.
	Hajdu, Tengely and Tijdeman \cite[Theorem~2.1]{HTT2009} solved
	\eqref{eq:ap} for $3\leq k<39$ with arbitrary positive integral $D$.
	Their solutions $(N,D,k,z)$ are
	\[
	(-4,3,3,2),\quad(-2,3,3,-2),\quad(-9,5,4,6),\quad(-6,5,4,6).
	\]
	The first two have $k=3$ and in the last two $D=5$ is not a cube. Thus their
	theorem gives the assertion for $4\leq k\leq38$ with $3\nmid k$.
	The case $k=2$ follows from Fermat's theorem for exponent three.
	Theorem~\ref{thm:main} covers a further 108 lengths prime to three
	between $40$ and $200$.
	
	For sufficiently large $k$, Pratt \cite[Theorem~1.2]{Pratt2026}
	treated primitive arithmetic progressions for
	$2\leq\ell\leq(\log\log k)^{1/5}$. For $\ell=3$ his theorem
	excludes nonzero solutions of \eqref{eq:ap} when
	\[
	k\geq\max\{k_0,\exp(\exp(243))\},
	\]
	where $k_0$ is the effectively computable constant in his theorem.
	Indeed, the condition on $\ell$ alone requires $\log\log k\geq3^5=243$, i.e., $
	k\geq \left\lceil e^{e^{243}}\right\rceil.$\\
	
	The goal of the article is two fold. Firstly, to find an explicit results for $k$'s that are not covered in Pratt \cite{Pratt2025}. Secondly, develop and extend the ideas from Hajdu, Tengely and Tijdeman \cite{HTT2009} for a larger range of $k$. Additionally, the ideas can be incoporated for $k>200$, however, just for the computational purposes and interests, the author stopped at $k=200$. The ideas in this paper are majorly developed from \cite{DLSS2023}, \cite{HTT2009}, and \cite{Pratt2025}.\\
	
	A related question concerns the equation
	\begin{equation}\label{eq:deleted}
		\Delta_a=\prod_{\substack{1\leq j\leq k\\j\ne a}}(x+j)=y^3,
		\qquad 1\leq a\leq k.
	\end{equation}
	Das, Laishram, Saradha and Sharma \cite{DLSS2023} studied the more
	general equation with a prime exponent in place of $3$ for
	$4\leq k\leq8$. In the case $(k,a)=(7,4)$ they exhibited the point
	$(-17/7,120/49)$ and asked for all the rational points on this curve
	\cite[p.~1710]{DLSS2023}. Pratt \cite[Theorem~1.1 and Corollary~1.2]{Pratt2025}
	solved the corresponding problem for primitive arithmetic progressions
	with one term omitted for $5\leq k\leq11$. In particular, he showed
	that the only non-trivial rational points for $(k,a)=(7,4)$ are
	\[
	\left(-\frac{17}{7},\frac{120}{49}\right)
	\quad\text{and}\quad
	\left(-\frac{39}{7},\frac{120}{49}\right).
	\]
	This example illustrates the effect of omitting a factor. If $b$ is
	the denominator of $x$, the denominator of the product in
	\eqref{eq:deleted} is $b^{k-1}$. For $k=7$ this is always a cube,
	whereas the full product has denominator $b^7$, forcing $b$ itself
	to be a cube.
	
	We outline the proof. Write $D=d^3$ and $M_i=N+id^3=a_i u_i^3$
	with $a_i$ positive and cube-free, as in \cite[Section~2]{BBGH2006}
	and \cite[Section~2]{Pratt2025}. Following
	\cite[pp.~1715--1716]{DLSS2023}, for each prime $p<k$ with $p\nmid d$
	we choose $h_p$ maximizing $\nu_p(M_{h_p})$. Since no term is
	omitted, $\nu_p(M_i)=\nu_p(i-h_p)$ for all $i\ne h_p$. The product
	condition then determines $\nu_p(a_{h_p})$. Thus $h_p$ determines
	the column $E_p=(\nu_p(a_i))_{0\leq i<k}$, but may vary with $p$.
	
	Our use of cubic characters is closely related to an argument of
	Hajdu, Tengely and Tijdeman \cite[pp.~221--223]{HTT2009}.
	In studying the equation $n+id=a_ix_i^3$, they consider those
	indices $i$ for which $a_i$ is a power of $2$ and compare the
	corresponding cubic residue classes modulo $7$ and $9$.
	We may interpret their argument as follows. Modulo both $7$ and
	$9$, the unit cube classes are represented by $1,2,4$. Assigning
	to these classes the values $0,1,2$ in $\F_3$, respectively, gives
	the cubic characters $\chi_7$ and $\chi_9$ in additive notation.
	Indeed, since the representatives are $2^0,2^1,2^2$, multiplying
	two classes amounts to adding their exponents modulo $3$. Thus,
	if $a_i=2^{\alpha_i}$, we have
	\[
	\chi_7(a_i)-\chi_9(a_i)
	=\alpha_i(\chi_7(2)-\chi_9(2))=0.
	\]
	Consequently, the contribution of the power of $2$ is eliminated,
	irrespective of the value of $\alpha_i$. Under this identification,
	the sets $E_1,E_2,E_3$ of \cite[p.~222]{HTT2009} correspond to
	the three possible values $0,2,1$, respectively, of the difference
	of the first and second coordinates in $\F_3$.
	
	We extend this idea by choosing pairs of auxiliary primes $q,r>k$,
	both congruent to $1$ modulo $3$, such that the corresponding
	cubic characters agree at many primes $p<k$.
	Indeed, writing $a_i=\prod_{p<k}p^{e_{p,i}}$, we have
	\[
	\chi_q(a_i)-\chi_r(a_i)
	=\sum_{p<k}e_{p,i}\bigl(\chi_q(p)-\chi_r(p)\bigr).
	\]
	Thus the contribution of every prime $p$ for which
	$\chi_q(p)=\chi_r(p)$ is eliminated simultaneously for all
	$i$. For instance, when $k=200$, each of the two characters
	corresponding to our first pair of auxiliary primes is nonzero
	at $28$ of the $46$ primes below $200$, whereas their difference
	is nonzero at only nine. This allows us to impose the first
	congruence condition without determining the exponents of the
	remaining $37$ primes in any of the coefficients $a_i$.
	
	For $50\leq k\leq200$ with $3\nmid k$, two such differences and
	five individual character conditions leave only the zero tuple and
	the tuples $(C_p(h))_{p<k}$ with a \emph{single} index $h$ common
	to all primes (Proposition~\ref{prop:sieve}). By Lemma~\ref{lem:always},
	all these tuples pass every such test. For a tuple indexed by $h$,
	the coefficients at distances $1$ and $2$ on the same side of $h$
	are $1$ and $2$, respectively. Subtracting the corresponding terms
	as in \cite[p.~1716]{DLSS2023}, we obtain $X^3+Y^3=2Z^3$.
	By Selmer \cite[p.~212, eq.~(1.4.2)]{Selmer1951}, this forces
	$M_h=0$. Fermat's theorem for exponent three excludes the zero tuple.
	
	In Section~\ref{sec:ten} we give a proof for $k=10$ using only
	the primes $13$ and $19$. In Section~\ref{sec:forty} we work out
	the first two stages for $k=40$, the first length under consideration
	beyond the range of \cite[Theorem~2.1]{HTT2009}.
	
	\section{\bf Preliminaries}\label{sec:columns}
	
	Throughout the paper we assume that $k\geq2$ and $3\nmid k$.
	For a prime $p$ and a nonzero integer $m$, let $\nu_p(m)$ denote
	the exponent of $p$ in $|m|$. Put $I=\{0,1,\ldots,k-1\}$ and let
	$\cP$ denote the set of primes less than $k$.
	
	Suppose that \eqref{eq:curve} has a rational solution $(x,y)$ with
	$y\neq0$. Write $x=n/b$, where $b>0$ and $\gcd(n,b)=1$. Since
	$\gcd(n+jb,b)=1$ for $1\leq j\leq k$, the denominator of $y^3$ in
	lowest terms is $b^k$. Thus $3\mid k\nu_p(b)$ for every prime $p$.
	Since $3\nmid k$, we have $b=d^3$ for some positive integer $d$.
	Put $N=n+d^3$ and $z=yd^k$. Then $z^3$ is an integer, and hence
	so is $z$. Since $d^3(x+i+1)=N+id^3$, we get
	\begin{equation}\label{eq:terms}
		M_i=N+id^3,\qquad \prod_{i\in I}M_i=z^3,\qquad
		\gcd(N,d)=1,\quad z\in\Z\setminus\{0\}.
	\end{equation}
	Conversely, a solution of \eqref{eq:terms} gives the rational point
	$(N/d^3-1,z/d^k)$ on \eqref{eq:curve}. We allow $d=1$.
	We write
	\begin{equation}\label{eq:factor}
		M_i=a_i u_i^3\quad (i\in I),
	\end{equation}
	where $a_i$ is a positive cube-free integer and $u_i$ is a nonzero
	integer. Thus $a_i$ is obtained by dividing $|M_i|$ by its largest
	cube divisor, and $u_i$ has the sign of $M_i$. We call
	$(a_0,\ldots,a_{k-1})$ the \emph{coefficient vector}. By
	\eqref{eq:terms}, $\prod_{i\in I}a_i$ is a cube.
	
	For distinct $i,j\in I$, we have
	\[
	\gcd(M_i,M_j)=\gcd(M_i,(j-i)d^3)=\gcd(M_i,j-i).
	\]
	Hence a prime $p\geq k$ divides at most one term of the product in
	\eqref{eq:terms}. Its exponent in that term is a multiple of three.
	Thus every prime divisor of $a_0\cdots a_{k-1}$ is less than $k$.
	
	For each $p\in\cP$ put
	\[
	e_{p,i}=\nu_p(a_i)\equiv\nu_p(M_i)\pmod 3,\qquad
	E_p=(e_{p,i})_{i\in I}\in\F_3^I.
	\]
	Here $\F_3=\Z/3\Z$, and we use the representatives $0,1,2$ when
	the entries occur as exponents. The column $E_p$ records the
	distribution of $p$ among the $a_i$. In particular, $e_{p,i}=0$
	means that $p\nmid a_i$, even if $p$ divides $M_i$ to a positive
	multiple of three. Since $\prod_i a_i$ is a cube, we have
	\[
	\sum_{i\in I}e_{p,i}=0\quad\text{in }\F_3.
	\]
	
	Suppose that $p\nmid d$. We shall see that the position $h$ of a
	term of maximum $p$-adic valuation determines the entire column
	$E_p$. The distances from $h$ determine the entries away from $h$,
	and the sum of the entries determines the one at $h$. Accordingly,
	for $h\in I$ define
	\begin{equation}\label{eq:column}
		C_p(h)_i=
		\begin{cases}
			\nu_p(i-h),& i\ne h,\\[2pt]
			-\displaystyle\sum_{j\in I,\ j\ne h}\nu_p(j-h),&i=h,
		\end{cases}
		\qquad\text{in }\F_3.
	\end{equation}
	Put $\cC_p=\{\zero\}\cup\{C_p(h):h\in I\}$, where $\zero$ denotes
	the zero column. We count a column only once, even if it arises
	from several indices.
	
	\begin{lemma}\label{lem:columns}
		Let $p\in\cP$. If $p\mid d$, then $E_p=\zero$. Otherwise, let
		$h$ be any index for which $\nu_p(M_h)$ is maximum. Then
		\[
		\nu_p(M_i)=\nu_p(i-h)\quad\text{for every }i\neq h.
		\]
		In particular, $E_p=C_p(h)$.
	\end{lemma}
	
	\begin{proof}
		Suppose that $p\mid d$. Since $\gcd(N,d)=1$, we have
		$M_i\equiv N\not\equiv 0\pmod p$ for every $i\in I$.
		Thus $E_p=\zero$.
		
		Now suppose that $p\nmid d$. Let $i\ne h$ and put
		$w=\nu_p(i-h)$. We first show that $\nu_p(M_h)\geq w$.
		This is clear if $w=0$. Otherwise, since $\gcd(p,d)=1$, the congruence
		\[
		N+jd^3\equiv 0\pmod{p^w}
		\]
		has a solution $j$ with $0\leq j\leq p^w-1$.
		Further, since $p^w\leq |i-h|<k$, we have $j\in I$.
		Thus $p^w\mid M_j$, and by the maximality of
		$\nu_p(M_h)$, we obtain
		\[
		\nu_p(M_h)\geq \nu_p(M_j)\geq w.
		\]
		
		On the other hand, we have
		\[
		\nu_p(M_i-M_h)=\nu_p((i-h)d^3)=\nu_p(i-h)=w.
		\]
		If $\nu_p(M_h)>w$, then writing
		$M_i=M_h+(i-h)d^3$, we obtain
		\[
		\nu_p(M_i)=\min\{\nu_p(M_h),\nu_p((i-h)d^3)\}=w.
		\]
		If $\nu_p(M_h)=w$, then $p^w\mid M_h$ and
		$p^w\mid (i-h)d^3$. Hence $p^w\mid M_i$. Further, by the
		maximality of $\nu_p(M_h)$, we have
		\[
		w\leq \nu_p(M_i)\leq \nu_p(M_h)=w.
		\]
		Thus $\nu_p(M_i)=\nu_p(i-h)$ in both cases.
		
		Finally, by \eqref{eq:factor}, we have
		\[
		\nu_p(a_i)\equiv \nu_p(M_i)\equiv \nu_p(i-h)\pmod 3
		\qquad (i\ne h).
		\]
		Since $\prod_{i\in I}M_i=z^3$, we also have
		\[
		\nu_p(a_h)\equiv
		-\sum_{\substack{i\in I\\i\ne h}}\nu_p(i-h)\pmod 3.
		\]
		Thus $E_p=C_p(h)$, by \eqref{eq:column}.
	\end{proof}
	
	The condition on the sum alone allows $3^{k-1}$ columns at $p$.
	Lemma~\ref{lem:columns} leaves at most $k+1$. We write
	$E=(E_p)_{p\in\cP}$ for the matrix with these columns, ordered by
	increasing $p$. Reading across row $i$ recovers
	\[
	a_i=\prod_{p\in\cP}p^{e_{p,i}}.
	\]
	Thus we can enumerate the candidate coefficient vectors by choosing
	one column from each $\cC_p$. These choices need not come from the
	same arithmetic progression. We shall use this last restriction in
	Section~\ref{sec:local}.
	
	\begin{example}\label{ex:ten}
		Let $k=10$. For $p=2$ and $h=3$, we get
		\[
		C_2(3)=(0,1,0,1,0,1,0,2,0,1).
		\]
		The entry at $3$ is $-5\equiv1\pmod 3$. On the other hand,
		$C_7(3)=\zero$, since no other index is congruent to $3$ modulo $7$.
		For $p=5,7$, each residue class contains at most two indices.
		A pair $i,i+p$ gives the two columns $\pm(e_i-e_{i+p})$,
		where $e_i$ denotes the $i$th coordinate vector. Hence
		$|\cC_p|=2(10-p)+1$. For $p=3$, the indices $0,9$ give the
		same column, as do $1,4,7$ and $2,5,8$, respectively. The
		indices $3$ and $6$ give two further nonzero columns. For $p=2$
		the ten columns are distinct and nonzero. Thus
		\[
		|\cC_2|=11,\quad |\cC_3|=6,\quad |\cC_5|=11,\quad |\cC_7|=7.
		\]
		Thus Lemma~\ref{lem:columns} gives $11\cdot6\cdot11\cdot7=5082$
		possibilities for $(a_0,\ldots,a_9)$.
	\end{example}
	
	\section{\bf Congruence conditions}\label{sec:local}
	
	We compare the cube classes of the $a_i$ with those of consecutive
	residues. We take an auxiliary prime $q>k$ so that $q$ divides
	none of the $a_i$. We further require $q\equiv1\pmod3$. Then
	$\F_q^\times$ is cyclic of order $q-1$ and its subgroup of cubes
	has index three.
	In particular, for $a\in\F_q^\times$ we have
	\[
	a^{(q-1)/3}=1\quad\Longleftrightarrow\quad
	a\in(\F_q^\times)^3.
	\]
	Indeed, every cube satisfies the equation on the left, and there
	are exactly $(q-1)/3$ nonzero cubes.
	
	Let $g_q$ be the least positive integer which is not a cube modulo
	$q$ and put $\omega_q=g_q^{(q-1)/3}$ in $\F_q$. Then
	$\omega_q\ne1$ and $\omega_q^3=1$. For every $a\in\F_q^\times$,
	the element $a^{(q-1)/3}$ is one of $1,\omega_q,\omega_q^2$.
	We write the cubic character additively by taking
	$\chi_q(a)\in\F_3$ to be the unique exponent satisfying
	\begin{equation}\label{eq:char}
		a^{(q-1)/3}=\omega_q^{\chi_q(a)}\quad\text{in }\F_q.
	\end{equation}
	Equivalently, $\chi_q(a)=j$ if and only if $a=g_q^j u^3$ for
	some $u\in\F_q^\times$, where $j\in\{0,1,2\}$. Multiplying the
	expressions for $a$ and $b$ gives
	\[
	\chi_q(ab)=\chi_q(a)+\chi_q(b)\quad\text{in }\F_3.
	\]
	Thus $\chi_q$ labels the three cube classes by $0,1,2$, with
	$\chi_q(g_q)=1$. The choice of the least noncube fixes this labeling
	when we compare two primes. In particular, $\chi_q(-1)=0$ and
	$\chi_q(au^3)=\chi_q(a)$ for $a,u\in\F_q^\times$. We leave
	$\chi_q(0)$ undefined.
	
	Let $\boldsymbol{\chi}_q=(\chi_q(p))_{p\in\cP}$ be a column, with
	the primes in the same order as in $E$. Applying $\chi_q$ to the
	factorization of each $a_i$ gives
	\[
	W_q(E):=E\boldsymbol{\chi}_q
	=\sum_{p\in\cP}\chi_q(p)E_p
	=\bigl(\chi_q(a_i)\bigr)_{i\in I}.
	\]
	Thus $W_q(E)$ records the cube classes of all the coefficients in
	order. A prime $p$ which is a cube modulo $q$ makes no contribution
	to this vector. We can therefore impose a condition on $W_q(E)$
	before choosing the column at any such $p$.
	
	For $v\in\F_3^I$ put
	\[
	\operatorname{supp}(v)=\{i\in I:v_i\ne0\},\qquad
	\wt(v)=|\operatorname{supp}(v)|.
	\]
	In particular, $\operatorname{supp}(E_p)=\{i:p\mid a_i\}$.
	Put
	\[
	b_p=\max_{C\in\cC_p}\wt(C),\qquad
	B_q=\sum_{\substack{p\in\cP\\\chi_q(p)\ne0}}b_p.
	\]
	Thus $b_p$ is the largest possible number of coefficients divisible
	by $p$ among the choices allowed by Lemma~\ref{lem:columns}.
	By \eqref{eq:column}, these indices lie in one residue class
	modulo $p$, so $b_p\leq\lceil k/p\rceil$. The inequality may be
	strict, since a multiple of $p$ in the progression can have
	valuation divisible by three.
	
	On the other hand, $\wt(W_q(E))$ counts the $a_i$ which are
	noncubes modulo $q$. Each such $a_i$ has a prime divisor which
	is itself a noncube modulo $q$. Counting the possible occurrences
	of these primes gives $\wt(W_q(E))\leq B_q$.
	
	We now obtain a second description of the possible values of
	$W_q(E)$, without choosing any of the columns. If $q\nmid d$,
	division by $d^3$ changes the progression modulo $q$ into
	\[
	m,m+1,\ldots,m+k-1,\qquad m\equiv Nd^{-3}\pmod q,
	\]
	without changing the cube class of any nonzero term. Thus we need
	only consider the $q$ possible starting residues $m$.
	
	Let $T_q$ be the set of vectors of cube classes which remain
	after imposing the sum and weight conditions on these shifts,
	together with $\zero$ to allow for $q\mid d$. More precisely,
	start with $T_q=\{\zero\}\subseteq\F_3^I$. For each $m\in\F_q$ form a vector
	$t=t^{(m)}$ by taking $t_i=\chi_q(m+i)$ when $m+i\ne0$ in
	$\F_q$. The sum of the entries of $W_q(E)$ is zero, since
	$\prod_i a_i$ is a cube. As $q>k$, at most one entry is missing. If this occurs
	at $h$, put
	\begin{equation}\label{eq:complete}
		t_h=-\sum_{i\ne h}t_i.
	\end{equation}
	If all entries were defined, discard $t$ unless $\sum_i t_i=0$
	in $\F_3$. In either case include the resulting vector in $T_q$
	if and only if $\wt(t)\leq B_q$. We retain distinct vectors only.
	
	\begin{lemma}\label{lem:local}
		Suppose that \eqref{eq:terms} holds. Then $W_q(E)\in T_q$.
	\end{lemma}
	\begin{proof}
		Suppose first that $q\mid d$. Then
		$N^k\equiv z^3\not\equiv0\pmod q$. As $3\nmid k$, it follows
		that $\chi_q(N)=0$. Since $M_i\equiv N\pmod q$ for all $i$,
		we get $W_q(E)=\zero$.
		
		Now let $q\nmid d$ and take $m$ as above. For each
		$i$ with $m+i\not\equiv0\pmod q$, we have
		\[
		\chi_q(a_i)=\chi_q(M_i)=\chi_q(d^3(m+i))=\chi_q(m+i).
		\]
		If $m+h\equiv0\pmod q$, we cannot evaluate $\chi_q(M_h)$.
		However, $\chi_q(a_h)$ is defined. Since each $E_p$ has
		coordinate sum zero, so does $W_q(E)$. This determines
		$\chi_q(a_h)$ by \eqref{eq:complete}. Finally,
		$\wt(W_q(E))\leq B_q$, as required.
	\end{proof}
	
	For two distinct primes $q,r$ as above, the linearity of the map
	$v\mapsto Ev$ over $\F_3$ gives
	\[
	W_q(E)-W_r(E)=E(\boldsymbol{\chi}_q-\boldsymbol{\chi}_r).
	\]
	Hence, by Lemma~\ref{lem:local},
	\begin{equation}\label{eq:pair}
		\sum_{p\in\cP}(\chi_q(p)-\chi_r(p))E_p\in T_q-T_r,
	\end{equation}
	where $T_q-T_r=\{a-b:a\in T_q,\ b\in T_r\}$. We take the
	difference in $\F_3^I$. In forming $T_q-T_r$ we allow the two
	residues $m$ to vary independently. Although \eqref{eq:pair}
	may be weaker than the two individual conditions, it involves
	only those primes $p$ for which $\chi_q(p)\ne\chi_r(p)$.
	
	For $k=200$, take $q=70852279$ and $r=18210823$.
	Each character is nonzero at $28$ of the $46$ primes below $200$.
	Their difference is nonzero only at
	\begin{equation}\label{eq:nine}
		13,\ 19,\ 31,\ 47,\ 107,\ 139,\ 163,\ 191,\ 199.
	\end{equation}
	Thus we can apply \eqref{eq:pair} without choosing the columns
	at the other $37$ primes.
	
	For $h\in I$ put $H(h)=(C_p(h))_{p\in\cP}$ and let
	\[
	\mathcal H_k=\{\zero\}\cup\{H(h):h\in I\}.
	\]
	To see why these tuples occur, suppose formally that $M_h=0$.
	Then $M_i=(i-h)d^3$, so that for $i\ne h$ the cube-free part of
	$|M_i|$ is that of $|i-h|$. These are precisely the coefficients
	given by $H(h)$ away from $h$. At $h$ we use the zero sum in
	\eqref{eq:column}. Thus the same index $h$ determines all the columns,
	whereas in Lemma~\ref{lem:columns} the index may depend on $p$. The following lemma shows that no
	choice of auxiliary primes can exclude these tuples.
	
	\begin{lemma}\label{lem:always}
		Every $E\in\mathcal H_k$ satisfies the conditions of
		Lemma~\ref{lem:local} and \eqref{eq:pair} for all admissible primes.
	\end{lemma}
	\begin{proof}
		This is clear for $E=\zero$. Let $E=H(h)$. Since
		$0<|i-h|<k$ for $i\ne h$, we have
		\[
		W_q(H(h))_i=\sum_{p\in\cP}\chi_q(p)\nu_p(i-h)
		=\chi_q(|i-h|)=\chi_q(i-h).
		\]
		Taking $m\equiv-h\pmod q$ gives all these entries. The entry
		at $h$ is given by \eqref{eq:complete}. Hence $W_q(H(h))\in T_q$.
		Subtracting the two conditions for $q$ and $r$ gives \eqref{eq:pair}.
	\end{proof}

	\begin{lemma}\label{lem:exclude}
		If \eqref{eq:terms} holds, then $E\notin\mathcal H_k$.
	\end{lemma}
	\begin{proof}
		If $E=\zero$, then $a_i=1$ for all $i$. Taking the first two terms
		of the progression we get
		\[
		u_0^3+d^3=u_1^3,
		\]
		contradicting Fermat's theorem for exponent three. This also settles
		the case $k=2$.
		
		We may therefore assume that $k\geq4$ and $E=H(h)$ for some $h\in I$.
		By \eqref{eq:column}, for $i\ne h$ the integer $a_i$ is the cube-free
		part of $|i-h|$. Take $s=1$ if $h+2<k$ and $s=-1$ otherwise.
		Since $k\geq4$, both $h+s$ and $h+2s$ belong to $I$. Hence
		\[
		a_{h+s}=1,\qquad a_{h+2s}=2.
		\]
		Subtracting the corresponding terms of the progression we get
		\[
		u_{h+s}^3+(sd)^3=2u_{h+2s}^3.
		\]
		By Selmer \cite[p.~212, eq.~(1.4.2)]{Selmer1951}, the only rational
		point on $X^3+Y^3=2Z^3$ with $Z\ne0$ is $(1:1:1)$. Since
		$u_{h+2s}\ne0$, we obtain $u_{h+s}=sd=u_{h+2s}$. Consequently,
		\[
		M_h=M_{h+s}-sd^3=(sd)^3-sd^3=0,
		\]
		contrary to \eqref{eq:terms}.
	\end{proof}
	
	\section{\bf The case \texorpdfstring{$k=10$}{k = 10}}\label{sec:ten}
	
	We give a proof of Theorem~\ref{thm:main} for $k=10$ which
	requires only the two primes $13$ and $19$. Suppose that
	$(x,y)\in\mathcal{C}_{10,3}(\Q)$ with $y\ne0$. By Example~\ref{ex:ten}
	we have $5082$ choices for $(E_2,E_3,E_5,E_7)$.
	For convenience, put $I^\ast=I\cup\{\ast\}$, $C_p(\ast)=\zero$
	and $H(\ast)=\zero$. We write the entries of a vector as a
	string of digits, starting with the entry at $0$.
	
	By Lemma~\ref{lem:local} we have
	\begin{equation}\label{eq:ten-tests}
		E_2+E_3-E_7\in T_{13},\qquad E_2+E_3+E_5\in T_{19}.
	\end{equation}
	Subtracting gives $E_5+E_7\in T_{19}-T_{13}$. Here the sets
	are small enough to use the two conditions separately.
	
	\smallskip
	\noindent\textit{Construction of the two sets.}
	The characters on the nonzero residues, in the order $1,\ldots,q-1$,
	are given by
	\[
	\begin{array}{c|c|c|l}
		q& g_q&\omega_q & \chi_q(1),\ldots,\chi_q(q-1)\\ \hline
		13 &2&3&011202202110\\
		19 &2&7&011212002200212110
	\end{array}
	\]
	For instance, $7^4\equiv9\equiv3^2\pmod{13}$, so that
	$\chi_{13}(7)=2$. Formula~\eqref{eq:column} gives
	$(b_2,b_3,b_5,b_7)=(5,4,2,2)$. Hence $B_{13}=B_{19}=11$.
	As the vectors have length ten, the weight condition is automatic.
	
	For $q=13$ we first consider $m=0,1,2$. A dash indicates a
	missing entry. We sum the known entries in $\Z$.
	\[
	\begin{array}{c|c|c|l}
		m & \text{entries} & \text{sum}
		&\text{decision}\\ \hline
		0&\text{--}011202202&10& t_0=-10=2\text{ in }\F_3\\
		1&0112022021&11&\text{discard}\\
		2&1120220211&12&\text{retain}
	\end{array}
	\]
	For $m=0$ we have obtained $2011202202$. The first entry is the
	required value of $\chi_{13}(a_0)$, even though $\chi_{13}(M_0)$
	is undefined in this case.
	
	There is a convenient way to account for all the shifts with a
	missing entry. For $q=13,19$ and $h\in I^\ast$ put
	\[
	L_q(h)=W_q(H(h)).
	\]
	The shift $m\equiv-h\pmod q$ gives exactly $L_q(h)$ by
	Lemma~\ref{lem:always}. This accounts for ten shifts at each
	prime. The zero vector also covers $q\mid d$. For the shifts
	with no missing entry the sums, reduced modulo three, are
	\[
	\begin{array}{c|c|c}
		q&m&\text{successive sums in }\F_3\\ \hline
		13&1,2,3&2,0,2\\
		19&1,\ldots,9&2,2,1,2,1,2,1,2,2
	\end{array}
	\]
	Thus, putting $v=1120220211$, we get
	\begin{equation}\label{eq:ten-targets}
		\begin{aligned}
			T_{13}&=\{L_{13}(h):h\in I^\ast\}\cup\{v\},\\
			T_{19}&=\{L_{19}(h):h\in I^\ast\}.
		\end{aligned}
	\end{equation}
	The respective cardinalities are $12$ and $11$.
	
	\smallskip
	\noindent\textit{Recovering $E_2,E_3,E_7$ from the first condition.}
	To eliminate $E_p$, we add the entries in each residue class
	modulo $p$. More precisely, for $p=5,7$ define $\rho_p\colon\F_3^{10}\to\F_3^p$ by
	\[
	(\rho_p x)_r=\sum_{\substack{0\leq i<10\\ i\equiv r\pmod p}}x_i,
	\qquad 0\leq r<p.
	\]
	For example,
	\[
	\rho_7 x=(x_0+x_7,x_1+x_8,x_2+x_9,x_3,x_4,x_5,x_6).
	\]
	Every $C\in\cC_p$ is supported on one residue class modulo $p$
	and has coordinate sum zero. Hence $\rho_p C=\zero$.
	Applying $\rho_7$ to the first condition in \eqref{eq:ten-tests}
	eliminates $E_7$.
	
	Put $D_h=C_2(h)+C_3(h)$ for $h\in I^\ast$. Since
	$L_{13}(h)=D_h-C_7(h)$, we need only compare
	$\rho_7 E_2+\rho_7 E_3$ with the $\rho_7D_h$ and with
	$\rho_7v=0200220$. All entries needed for this comparison follow
	from \eqref{eq:column}. We include the last column for the test at $19$.
	
	\begin{center}
		\small
		\begin{tabular}{@{}c c c c c@{}}
			\toprule
			$h$ & $\rho_7 C_2(h)$ & $\rho_7 C_3(h)$ & $\rho_7D_h$ & $\rho_5D_h$\\
			\midrule
			$\ast$&0000000&0000000&0000000&00000\\
			$0$&2010201&2021001&1001202&12111\\
			$1$&1201020&1100100&2001120&20211\\
			$2$&1110102&0110010&1220112&22221\\
			$3$&2111010&1010001&0121011&22212\\
			$4$&2210001&1100100&0010101&22221\\
			$5$&1221000&0110010&1001010&12222\\
			$6$&1120101&1011000&2101101&21222\\
			$7$&1112010&1100100&2212110&12222\\
			$8$&0210201&0110010&0020211&11202\\
			$9$&1021020&2021001&0012021&11121\\
			\bottomrule
		\end{tabular}
	\end{center}
	
	There are eleven distinct entries in the second column and six in
	the third. These account for all the distinct $C_2$ and $C_3$
	columns, respectively. For any target $w$, subtract each of the
	six distinct third-column entries from $w$ and look for the result
	in the second column. For instance, for $w=0121011$, taking the
	third-column entries in rows $\ast,0,1,2,3,6$ gives
	\[
	0121011,\ 1100010,\ 2021211,\ 0011001,\ 2111010,\ 2110011.
	\]
	Only $2111010$ occurs in the second column, at $h=3$. The entry
	subtracted was $1010001$, also from row $3$.
	
	Repeating this calculation, we find exactly one pair
	$(E_2,E_3)$ for each $\rho_7D_h$, namely
	$(C_2(h),C_3(h))$. For the extra target $0200220$ the six
	differences are
	\[
	0200220,\ 1212222,\ 2100120,\ 0120210,\ 2220222,\ 2222220.
	\]
	None occurs in the second column. Thus the shift $m=2$, though
	retained in $T_{13}$, gives no coefficient tuple. As the
	$\rho_7D_h$ are distinct, we now know the target $L_{13}(h)$.
	Returning to the original equation gives
	\[
	E_7=D_h-L_{13}(h)=C_7(h).
	\]
	There are eleven triples $(E_2,E_3,E_7)$. Each still admits all
	eleven choices of $E_5$, giving $121$ full tuples.
	
	\smallskip
	\noindent\textit{Determining $E_5$.}
	For a surviving triple indexed by $h$, the second condition in
	\eqref{eq:ten-tests} says that for some $j\in I^\ast$,
	\[
	D_h+E_5=L_{19}(j)=D_j+C_5(j).
	\]
	Applying $\rho_5$ gives $\rho_5D_h=\rho_5D_j$. By the last column
	of the table the only possibilities with $h\ne j$ are
	\[
	\begin{array}{c|cccc}
		(h,j)&(2,4)&(4,2)&(5,7)&(7,5)\\ \hline
		\wt(D_j+C_5(j)-D_h)&8&4&4&8
	\end{array}
	\]
	For instance, $(h,j)=(4,2)$ would give $E_5=2200011000$.
	All four possibilities contradict $b_5=2$. Hence $j=h$ and
	$E_5=C_5(h)$. This proves that the two tests leave precisely
	$\mathcal H_{10}$.
	
	To see what this means for the progression, take $h=3$.
	By \eqref{eq:column} the product of the coefficients away from
	$3$ is $3!\,6!=2^5 3^3 5$. Hence $a_3=2\cdot5^2=50$ and
	\[
	(a_0,\ldots,a_9)=(3,2,1,50,1,2,3,4,5,6).
	\]
	In particular, $M_4=u_4^3$ and $M_5=2u_5^3$. Subtracting, we get
	$u_4^3+d^3=2u_5^3$, whence $u_4=d$ as in the proof of
	Lemma~\ref{lem:exclude}. This gives $M_3=M_4-d^3=0$.
	
	Lemma~\ref{lem:exclude} rules out all eleven tuples, including
	the zero tuple. We conclude that
	\[
	\mathcal{C}_{10,3}(\Q)=\{(-j,0):1\leq j\leq10\}.
	\]
	
	\section{\bf Determination of the coefficient vectors}\label{sec:sieve}
	
	We now show that the conditions obtained in Section~\ref{sec:local}
	suffice to restrict $E$ to $\mathcal H_k$ for the values of $k$ under
	consideration. Each condition is of the form
	\begin{equation}\label{eq:test}
		\sum_{p\in\cP}f(p)E_p\in T.
	\end{equation}
	Fixing $t\in T$ gives a system of $k$ linear equations over
	$\F_3$, one for each $i\in I$. The restriction $E_p\in\cC_p$
	ties these equations together, since choosing a column fixes
	all its entries at once.
	
	For a prime $q$ we take $(f,T)=(\chi_q,T_q)$ and for an ordered
	pair $(q,r)$ we take $(f,T)=(\chi_q-\chi_r,T_q-T_r)$.
	
	For $2\leq k\leq49$, we take successively
	\[
	133813,\ 271,\ 373,\ 103,\ 109,\ 127,\ 211.
	\]
	For $k=2,4,5$ we also take $7$ at the end. For $50\leq k\leq200$,
	we use seven conditions, beginning with the two pairs
	\[
	(70852279,18210823),\qquad (196420387,192755317),
	\]
	followed by the primes
	\[
	149766391,\ 8343703,\ 727,\ 229,\ 271.
	\]
	Let $\cS_k$ denote the set of all $E\in\prod_{p\in\cP}\cC_p$
	satisfying \eqref{eq:test} for the above choices corresponding to $k$.
	By Lemma~\ref{lem:always}, $\mathcal H_k\subseteq\cS_k$. The point
	is that these few conditions suffice to give the reverse inclusion.
	
	\begin{proposition}[Computer-assisted]\label{prop:sieve}
		Let $2\leq k\leq200$ and $3\nmid k$. Then
		\begin{equation}\label{eq:equality}
			\cS_k=\mathcal H_k=\{\zero\}\cup\{(C_p(h))_{p\in\cP}:h\in I\}.
		\end{equation}
		Further, $|\cS_2|=1$ and $|\cS_k|=k+1$ for $k\geq4$ in this range.
	\end{proposition}
	
	A partial tuple records the columns at the primes which have
	occurred with nonzero coefficient in at least one of the conditions
	used so far. All other columns are still arbitrary. We start with
	the empty tuple. At a given stage divide the primes with $f(p)\ne0$
	into two sets, $O$ and $J$, according as the column at $p$ has
	already been chosen or is to be chosen at this stage.
	For each partial tuple retained at the preceding stage and each
	$t\in T$, we have to solve
	\begin{equation}\label{eq:residual}
		\sum_{p\in J} f(p)E_p=v,\qquad
		v=t-\sum_{p\in O}f(p)E_p,\quad E_p\in\cC_p.
	\end{equation}
	Thus $\wt(v)$ is the number of indices at which the contribution
	of the columns already chosen differs from $t$. At each of these
	indices at least one of the new columns must be nonzero.
	We proceed as follows.
	\begin{enumerate}
		\item[(i)] If $\wt(v)>\sum_{p\in J}b_p$, we discard this possibility.
		If $J$ is empty, we retain the tuple if and only if $v=\zero$.
		\item[(ii)] Suppose $J\ne\varnothing$ and $v\ne\zero$. Fix an $i$ for which
		$v_i\ne0$. For each $p\in J$, we consider every $C\in\cC_p$ with
		$C_i\ne0$.
		\item[(iii)] Suppose $J\ne\varnothing$ and $v=\zero$. Fix any one $p\in J$
		and consider every $C\in\cC_p$, including the zero column.
	\end{enumerate}
	For each choice in (ii) or (iii), we put $E_p=C$, replace $J$ by
	$J\setminus\{p\}$ and $v$ by $v-f(p)C$, and repeat the procedure.
	At the end of each stage we remove repeated tuples.
	
	\begin{lemma}\label{lem:recursive}
		The above procedure gives all the tuples satisfying the conditions
		imposed up to and including the current stage, restricted to the
		primes considered so far.
	\end{lemma}
	\begin{proof}
		Fix a tuple from the preceding stage and a vector $t\in T$.
		Condition (i) follows from the fact that the weight of a sum is at
		most the sum of the weights. In (ii), at least one summand of
		\eqref{eq:residual} is nonzero at $i$. Thus for any solution we
		consider at least one of its columns at this step. In (iii) we
		consider all the choices for the fixed prime. In either case the
		equation for the remaining columns is precisely \eqref{eq:residual}
		with the indicated substitutions. An induction on $|J|$ gives
		all its solutions.
		
		For each prime in $J$, the coefficient at that prime was zero in
		all preceding conditions. Hence no choice made at the present stage
		affects these conditions. Taking the union over all $t$ and all
		previous tuples proves the lemma by induction on the stages.
	\end{proof}
	
	\begin{remark}
		It is necessary to consider nonzero columns in (iii). For instance,
		take $k=200$. In the third step, $q=149766391$ and the primes
		$131,127,193,197$ occur for the first time, each with character
		value $1$. We have
		\[
		\begin{aligned}
			C_{131}(131)&=e_0-e_{131}, & C_{127}(4)&=e_{131}-e_4,\\
			C_{193}(197)&=e_4-e_{197}, & C_{197}(0)&=e_{197}-e_0.
		\end{aligned}
		\]
		The sum of these four nonzero columns is zero.
	\end{remark}
	
	\begin{table}[!htb]
		\centering
		\caption{Number of distinct partial tuples after each stage.}\label{tab:counts}
		\smallskip
		\begin{tabular}{r*{7}{r}}
			\toprule
			$k$ & 1 & 2 & 3 & 4 & 5 & 6 & 7 \\
			\midrule
			40 & 41 & 41 & 41 & 41 & 41 & 41 & 41\\
			50 & 51 & 93 & 51 & 51 & 53 & 51 & 51\\
			100 & 101 & 251 & 101 & 101 & 101 & 101 & 101\\
			157 & 198 & 188 & 324 & 432 & 180 & 158 & 158\\
			158 & 197 & 195 & 339 & 457 & 175 & 159 & 159\\
			175 & 208 & 210 & 454 & 966 & 182 & 176 & 176\\
			199 & 340 & 222 & 790 & 640 & 298 & 224 & 200\\
			200 & 367 & 225 & 1045 & 733 & 295 & 225 & 201\\
			\bottomrule
		\end{tabular}
	\end{table}
	
	\begin{proof}[Proof of Proposition~\ref{prop:sieve}]
		It remains to prove $\cS_k\subseteq\mathcal H_k$. We carry out
		the above computation
		for each of the 133 values of $k$. At each prime $p$ we label the
		distinct columns of $\cC_p$ by distinct integers. We check that
		every $p<k$ occurs with nonzero coefficient in at least one of the
		conditions. Thus, by Lemma~\ref{lem:recursive}, the final list of
		tuples of labels represents all of $\cS_k$.
		
		Separately, for each $h\in I$, we form the tuple of labels of the
		columns $C_p(h)$ as $p$ runs through $\cP$. To these tuples we add
		the tuple corresponding to the zero array. The SageMath program described in
		Section~\ref{sec:reproduce} verifies that the two sets of tuples
		coincide for each $k$ and checks the stated cardinalities. When $k=2$, the set $\cP$
		is empty, so there is only one tuple.
	\end{proof}
	
	Table~\ref{tab:counts} gives the intermediate counts for some
	values of $k$. For $k=200$, the first condition
	gives $367$ tuples on the nine primes in \eqref{eq:nine}. The second
	introduces six more primes and leaves $225$ tuples. The third
	introduces nine more primes and gives $1045$ tuples. Thus the
	number of tuples can increase when additional primes are considered.
	The last two conditions, at $229$ and $271$, reduce the $295$ tuples
	at the fifth stage to $225$ and then to $201$, respectively.
	
	\subsection{\bf The first two stages for \texorpdfstring{$k=40$}{k = 40}}\label{sec:forty}
	
	We explain the first two entries in the row corresponding to
	$k=40$ in Table~\ref{tab:counts}. As in Section~\ref{sec:ten},
	$I^\ast=I\cup\{\ast\}$ with $C_p(\ast)=\zero$. From \eqref{eq:column} and
	\eqref{eq:char} we get the following table.
	\begin{center}
		\small
		\setlength{\tabcolsep}{3.5pt}
		\begin{tabular}{@{}c*{12}{r}@{}}
			\toprule
			$p$ & 2&3&5&7&11&13&17&19&23&29&31&37\\
			\midrule
			$|\cC_p|$      &41&36&41&16&33&17&29&37&35&23&19&7\\
			$b_p$           &18&14&8&6&3&3&3&3&2&2&2&2\\
			$\chi_{133813}(p)$ &1&0&2&1&0&0&0&0&0&0&0&0\\
			$\chi_{271}(p)$    &1&0&2&1&1&0&2&0&0&0&0&1\\
			\bottomrule
		\end{tabular}
	\end{center}
	For instance, the pairs of indices differing by $37$
	are $(0,37),(1,38)$ and $(2,39)$. Each pair gives two nonzero
	columns. Including the zero column, we get $|\cC_{37}|=7$.
	
	We also explain why $b_2=18$. Of the $20$ indices of the same
	parity as $h$, at least two satisfy $i-h\equiv8\pmod{16}$.
	At each of these indices $\nu_2(i-h)=3$, so the corresponding
	entry of $C_2(h)$ is zero. Thus $b_2\leq18$. For $h=3$, the
	only zero entries among the odd indices occur at $11$ and $27$.
	Hence equality holds.
	
	\smallskip
	\noindent\textit{First stage.}
	Initially we have
	$62\,402\,257\,523\,833\,920$ possible coefficient vectors.
	Take $q=133813$. Then $g_q=2$, $\omega_q=71672$ and we require
	\[
	U:=E_2+2E_5+E_7\in T_q.
	\]
	Thus $O=\varnothing$ and $J=\{2,5,7\}$. Since
	$B_q=18+8+6=32$, at least eight of the $a_i$ must be cubes
	modulo $q$.
	
	To form $T_q$, we consider $m=0,\ldots,q-1$ as in
	Section~\ref{sec:local}. For $m=1$ the sum of the forty entries,
	taken in $\Z$, is $28$. For $m=1901$ the sum is $51$, but $33$
	entries are nonzero. Thus we discard the first vector on account
	of its sum and the second on account of its weight. For
	$m=q-3$ the entry at $3$ is missing. The other entries have
	sum $26$, so we put $t_3=-26=1$ in $\F_3$.
	
	In all, $88\,997$ shifts fail the condition on the sum and a
	further $868$ fail the condition on the weight. The remaining
	$43\,908$ shifts with all entries defined and the $40$ shifts
	completed by \eqref{eq:complete} give distinct nonzero vectors.
	Including $\zero$, we have $|T_q|=43\,949$.
	
	There are $41\cdot41\cdot16=26\,896$ choices for
	$(E_2,E_5,E_7)$. Forming $U$ for each of them gives $26\,880$
	distinct sums. We keep every triple giving a sum in $T_q$.
	Direct comparison gives exactly $41$ triples, namely
	\[
	(C_2(h),C_5(h),C_7(h)),\qquad h\in I^\ast.
	\]
	Indeed, all these triples occur by Lemma~\ref{lem:always}, and
	their first columns are distinct. For $h=3$, each of $C_2(3),C_5(3)$ and $C_7(3)$
	has entry $1$ at $3$. Hence $U_3=1+2+1=1$ in $\F_3$, in
	agreement with the entry obtained above for $m=q-3$.
	
	\smallskip
	\noindent\textit{Second stage.}
	Take $q=271$. We have $g_q=2$, $\omega_q=242$, $B_q=40$ and
	$|T_q|=125$. Indeed, $147$ of the $271$ shifts fail the
	sum condition and the weight condition is automatic. The characters at $133813$ and $271$ agree on
	$2,5,7$. We now have $O=\{2,5,7\}$ and $J=\{11,17,37\}$.
	For each triple retained above and each
	$t\in T_{271}$, equation~\eqref{eq:residual} becomes
	\[
	E_{11}+2E_{17}+E_{37}=t-U.
	\]
	Since $b_{11}+b_{17}+b_{37}=3+3+2=8$, the vectors $t$ and $U$
	must agree at $32$ or more indices. Of the $41\cdot125=5125$
	pairs, exactly $41$ satisfy this condition. For the triple
	corresponding to $h$, Lemma~\ref{lem:always} supplies one such
	$t$, namely $W_{271}(H(h))$. Hence this is the only one.
	
	The $33\cdot29\cdot7=6699$ choices for $(E_{11},E_{17},E_{37})$
	give distinct sums on the left. Consequently, each triple from
	the first stage has a unique extension, obtained by taking
	$E_p=C_p(h)$ for $p=11,17,37$ with the same $h$ as before.
	
	For instance, let $h=3$. Taking $m=268$ modulo $271$, we obtain
	\[
	t-U=2e_3+e_{14}+2e_{20}+e_{25}+e_{36}+2e_{37}.
	\]
	Indeed, by \eqref{eq:column},
	\[
	C_{11}(3)=e_{14}+e_{25}+e_{36},\qquad
	C_{17}(3)=e_3+e_{20}+e_{37},\qquad C_{37}(3)=\zero.
	\]
	
	Thus the first $41$ in Table~\ref{tab:counts} counts triples
	and the second counts tuples of six columns. Multiplying in
	each case by the number of choices for the remaining columns,
	we get $95\,125\,392\,566\,820$ and $14\,199\,939\,180$
	possible coefficient vectors, respectively.

	\section{\bf Proof of Theorem \ref{thm:main}}\label{sec:proof}
	
	\begin{proof}
		Suppose that $(x,y)\in\mathcal{C}_{k,3}(\Q)$
		with $y\ne0$. By
		Lemmas~\ref{lem:columns} and~\ref{lem:local}, we have $E\in\cS_k$.
		Proposition~\ref{prop:sieve} now gives $E\in\mathcal H_k$,
		contrary to Lemma~\ref{lem:exclude}. Hence $y=0$ and
		\eqref{eq:curve} gives $x=-j$ for some $1\leq j\leq k$.
	\end{proof}

	\section{\bf Details of the computation}\label{sec:reproduce}
	
	\subsection{\bf Computation of the characters}
	For each auxiliary prime $q$, we determine $g_q$ and $\omega_q$
	in $\F_q$ and use \eqref{eq:char} to compute $\chi_q(a)$ for
	$1\leq a<\sqrt q$ and for the primes $p<k$.
	For $\sqrt q<a<q$ we use
	\[
	\chi_q(a)=\chi_q(q\bmod a)-\chi_q(\lfloor q/a\rfloor).
	\]
	Indeed, $q\bmod a\equiv-a\lfloor q/a\rfloor\pmod q$ and $-1$ is a
	cube. Both arguments on the right are positive and smaller than $a$.
	
	In forming $T_q$ we consider several lengths at a time. Fix $m$
	and let $k_0$ be the smallest of these lengths. Count the nonzero
	character values among $m,\ldots,m+k_0-1$, counting an undefined
	value as zero for this estimate. This gives a lower bound for the
	weight of each completed vector. If this count exceeds the largest
	of the corresponding bounds $B_q$, we discard $m$ for all these
	lengths. Otherwise we apply the bound and the rule \eqref{eq:complete}
	separately for each length.
	
	We use Cython to construct the sets $T_q$ and to solve
	\eqref{eq:residual} recursively. In the latter calculation we
	represent a vector in $\F_3^I$ by the two sets of indices at
	which its entries are $1$ and $2$, respectively.
	
	\subsection{\bf The cases \texorpdfstring{$k=10,11$}{k = 10, 11}}
	As a check on Section~\ref{sec:ten}, we repeat the calculation
	for $k=10,11$ using cubic residues directly. Put $R_q=\{a^3:a\in\F_q\}$. If $q\mid d$, then
	$1\in a_iR_q$ for every $i$, by the proof of Lemma~\ref{lem:local}.
	Otherwise there exists an $m\in\F_q$ such that
	$m+i\in a_iR_q$ for all $i$. We retain a tuple if either condition
	holds. Starting with the tuples given by Lemma~\ref{lem:columns},
	we get the following counts.
	\[
	\begin{array}{c|r|r|r}
		k&\text{Initial}&\text{After }13&\text{After }13\text{ and }19\\ \hline
		10&5082&121&11\\
		11&8640&120&12
	\end{array}
	\]
	In both cases the final set is precisely $\mathcal H_k$.
	
	\subsection{\bf Verification for all 133 lengths}
	We carried out the computation on CoCalc using SageMath with a
	single worker. The three files are included as comments at the
	end of the \LaTeX{} source. In the directory containing the
	source, we used the following commands to extract the files
	and run the program.
	\begin{footnotesize}
		\begin{verbatim}
			src=ES-das-cubes.tex
			sed -n 's/^%S //p' "$src" > verify.sage
			sed -n 's/^%V //p' "$src" > verify_cubic.py
			sed -n 's/^%C //p' "$src" > cubic_steps.pyx
			time SIEVE_JOBS=1 sage verify.sage | tee my_results.txt
		\end{verbatim}
	\end{footnotesize}
	The computation took $2$ minutes and $56.250$ seconds.
	
	The first two lines of \texttt{my\_results.txt} give the counts
	obtained by the direct calculation for $k=10,11$. Each of the
	next $133$ lines gives $k$ and the number of distinct tuples
	retained at each stage. For $k=2,4,5$, the eighth count
	corresponds to the additional prime $7$.
	
	For each $k$, the program compares the two sets in
	\eqref{eq:equality} and prints \texttt{OK} if they coincide
	and have the cardinality stated in Proposition~\ref{prop:sieve}.
	All $133$ cases passed this check, and we obtained
	\[
	\sum_{\substack{2\leq k\leq 200\\3\nmid k}} |\cS_k|=13\,597.
	\]
	
	\section*{Code and data availability}
	
	The SageMath programs used to verify Proposition~\ref{prop:sieve},
	together with the complete computational results for all $133$
	values of $k$, are available at
	\url{https://doi.org/10.5281/zenodo.25685378}.
	
	\section*{Acknowledgments}
	The author's research is partially supported by the National Science Foundation (DUE-2500154).\\
	
	\section*{Declaration of generative AI and AI-assisted
		technologies in the manuscript preparation process}
	
	The author used ChatGPT for literature searches, \LaTeX{}
	preparation, and assistance with the implementation and
	verification of the SageMath computations. All the substantial mathematical ideas originated from \cite{Pratt2025}, \cite{HTT2009}, and the author's earlier joint work \cite{DLSS2023}. The author has independently verified the mathematical computations and assumes full responsibility for the contents of this article.
	
	\bibliographystyle{plain}

\end{document}